\documentclass[11pt,reqno]{amsart}
\usepackage[T1]{fontenc}
\usepackage{lmodern}
\usepackage[a4paper,margin=26mm,vmargin=24.5mm]{geometry}
\usepackage{amsmath,amssymb,mathtools}
\usepackage[hidelinks]{hyperref}
\hypersetup{pdftitle={The double ramification hierarchy of the relative projective line and the 2D-Toda hierarchy},pdfsubject={Version 134}}
\newtheorem{theorem}{Theorem}[section]
\newtheorem{proposition}[theorem]{Proposition}
\newtheorem{lemma}[theorem]{Lemma}
\newtheorem{corollary}[theorem]{Corollary}
\theoremstyle{remark}\newtheorem{remark}[theorem]{Remark}
\numberwithin{equation}{section}
\newcommand{\M}{\overline{\mathcal M}}
\newcommand{\DR}{\mathrm{DR}}
\newcommand{\eps}{\varepsilon}
\newcommand{\U}{\mathcal U}
\newcommand{\Ss}{\mathcal S}
\newcommand{\dd}{\partial_x}
\newcommand{\res}{\operatorname{res}}

\newcommand{\PP}{\mathbb P}
\newcommand{\QQ}{\mathbb Q}
\newcommand{\LL}{\Lambda}

\newcommand{\gr}{\bar g}
\newcommand{\ev}{\operatorname{ev}}
\newcommand{\st}{\operatorname{st}}
\allowdisplaybreaks[2]
\title[Relative double ramification hierarchy and 2D-Toda]{The double ramification hierarchy of the relative projective line and the 2D-Toda hierarchy}

\begin{document}
\author{Paolo Rossi}
\address{P. Rossi:\newline Dipartimento di Matematica ``Tullio Levi-Civita'', Universit\`a degli Studi di Padova,\newline
Via Trieste 63, 35121 Padova, Italy}
\email{paolo.rossi@math.unipd.it}
\begin{abstract}
We consider the infinite-rank partial cohomological field theory associated to the Gromov--Witten theory of the projective line relative to two points, with signed contact orders. We show that its double ramification hierarchy admits a reduction to the 2D-Toda hierarchy. The fields of the reduced hierarchy correspond to the ordinary point class and to insertions of negative contact order at the two relative points. The restricted DR normal coordinates for these relative insertions are shifted and rescaled residues of powers of the two Lax operators. The proof uses the linear terms of the first two primary flows at the constant solution and a single nonlinear equation obtained from degree-one relative Gromov--Witten theory. A rigidity argument based on the linearized scalar 2D-Toda equation and commutativity determines all nonlinear terms by induction on polynomial degree. We obtain closed formulas for all stable genus zero primary relative Gromov--Witten invariants with arbitrary signed contact orders. We also evaluate, in every genus, the four-point intersection of the degree-zero relative class with contact orders \((1,1,-1,-1)\), the top Hodge class and the double ramification cycle with weights \((0,0,a,-a)\).
We recover the cotangent product and metric of the Frobenius manifold of Carlet, Dubrovin and Mertens from the relative quantum product. In genus zero, the primary flows indexed by positive contact orders form two descendant sequences of its orthogonally calibrated principal hierarchy.
\end{abstract}
\maketitle
\tableofcontents

\section{Introduction}

Let \(D=\{0,\infty\}\subset\PP^1\). Tseng and You \cite{TY} show that, for sufficiently large coprime \(r,s\), the orbifold Gromov--Witten classes of \(\PP^1\) with stabilizers of orders \(r,s\) at \(0,\infty\), after multiplication by suitable powers of \(r\) and \(s\), depend polynomially on \(r,s\). The constant terms of these polynomials define the relative Gromov--Witten theory of \((\PP^1,D)\) with signed (positive and negative) contact orders.

The resulting partial cohomological field theory has infinite rank. Besides the unit and point class of \(\PP^1\), its space of insertions has one generator for each point of \(D\) and each nonzero signed contact order.

The stationary relative theory of \(\PP^1\) has an infinite-wedge description due to Okounkov and Pandharipande \cite{OP}. In this description the parts of the two relative profiles label the 2D-Toda times, as in the 2D-Toda description of double Hurwitz numbers \cite{Oko}. Tseng \cite{Tseng} constructs a master 2D-Toda tau sequence for stationary invariants with fixed lists of negative contact orders.

Here we use the gluing axiom at separating nodes to construct the double ramification hierarchy \cite{Bur,BRquad,BRZ}. Its coefficients are intersections on \(\M_{g,n}\) of the stabilized relative classes with the top Hodge class, a power of a psi class and a DR cycle whose weights are independent of the contact orders. The DR flows preserve the subspace where the fields corresponding to the unit and to insertions of positive contact order vanish. Apart from spatial translation, only the primary flows \(\frac{\partial}{\partial t_0^{(\nu,k)}}\) indexed by contact orders \(k>0\) at \(\nu\in D\) can be nonzero on this subspace. They form the 2D-Toda hierarchy.

For the absolute Gromov--Witten CohFT of \(\PP^1\), the rank-two DR hierarchy is Miura equivalent to the extended Toda hierarchy \cite[Theorem 1.1 and Section 7]{BRrec}. The relative theory has two infinite families of fields and yields the full pair of 2D-Toda Lax operators. Our method follows the KP reduction of Buryak, Rossi and Zvonkine \cite[Section 3]{BRZ} in using homogeneity to restrict the DR vector fields, using DR normal coordinates, and combining a few families of explicitly computed intersection numbers with commutativity. Linearizing the second-order scalar 2D-Toda equation~\eqref{scalar} along the primary flows and integrating once in \(x\) gives an equation for the normal coordinates (see~\eqref{wave}). We use it to constrain the difference between the two hierarchies' first-order evolutionary equations. In the class of evolutionary derivations considered in Section~\ref{sec:unique}, this equation and commutativity uniquely determine the first two primary flows from their linear terms. The key observation is that these linear terms shift the field indices in opposite directions, up to a common differential operator and a scalar. The only geometric computations we need are the three-point instances of \eqref{three} used in Lemmas~\ref{normal} and~\ref{support} and the degree-one integrals with point insertions in Proposition~\ref{mixed}. Remarkably, all the intersection numbers needed in the proof of Theorem~\ref{main} reduce to a single family of three-point quadratic double ramification integrals with the top Hodge class \(\lambda_g\), computed by Buryak and the author in \cite{BRquad} (see~\eqref{quadratic}). In Section~\ref{genuszero} we use generating series for the dispersionless flows to compute all stable genus zero primary relative invariants, recovering \cite[Proposition B.2]{KW} as a special case. In Section~\ref{cdm} we express the cotangent multiplication and metric of the Frobenius manifold of Carlet, Dubrovin and Mertens \cite{CDM} in terms of the relative quantum product.

Write \(e_1,e_P\) for the unit and point class of \(\PP^1\), and \(e_{\nu,k}\) for the insertion of contact order \(k\in\mathbb Z\setminus\{0\}\) at \(\nu\in D\). For each of these basis vectors \(e_\alpha\), denote the DR field by \(u^\alpha\) and the times by \(t^\alpha_d\), \(d\ge0\). Let \(Q\) be the Novikov variable. Consider the subspace
\begin{equation}\label{U}
\U=\{u^1=u^{0,k}=u^{\infty,k}=0,\ k\ge1\},
\end{equation}
including the vanishing of all their spatial derivatives. Its coordinates are \(u^P,u^{0,-k},u^{\infty,-k}\), \(k\ge1\). The Hamiltonian vector fields restrict to \(\U\). As in the KP reduction, the variational derivatives with respect to the fields set to zero on \(\U\) have to be taken before restriction.

Put \(\LL=e^{\eps\dd}\), \(S(z)=(e^{z/2}-e^{-z/2})/z\), with \(S(0)=1\), and define
\[
 \Ss=S(\eps\dd),\qquad \Delta=\dd\Ss=\frac{\LL^{1/2}-\LL^{-1/2}}{\eps}.
\]
Our convention for the 2D-Toda operators is
\begin{equation}\label{ops}
 L=\LL+\sum_{i\le0}\ell_i\LL^i,\qquad
 \bar L=\rho\LL^{-1}+\sum_{i\ge0}\bar\ell_i\LL^i .
\end{equation}
The residue is the coefficient of \(\LL^0\).

\begin{theorem}\label{main}
All DR vector fields preserve \(\U\). On \(\U\) the flow \(\frac{\partial}{\partial t_0^1}\) is spatial translation, and the only other possibly nonzero flows are the primary flows \(\frac{\partial}{\partial t_0^{(\nu,k)}}\) with \(\nu\in D\) and \(k>0\). Define
\begin{equation}\label{coordsintro}
v_{\nu,k}=\left.\frac{\delta\gr_{(\nu,k),0}}{\delta u^1}\right|_{\U},\qquad k\ge1 .
\end{equation}
After inverting \(Q\), the formal change of coordinates
\begin{equation}\label{mapintro}
 \rho=Qe^{\Ss u^P},\qquad
 \res L^k=k\LL^{1/2} v_{0,k},\qquad
 \res\bar L^k=k\LL^{1/2} v_{\infty,k}
\end{equation}
is invertible near the constant solution \(L=\LL,\ \bar L=Q\LL^{-1}\). It takes the flows \(\frac{\partial}{\partial t_0^{(\nu,k)}}\), \(k\ge1\), restricted to \(\U\), to the flows of the 2D-Toda hierarchy. In the conventions of \eqref{toda}, the times satisfy \(t_0^{(0,k)}=k s_k\) and \(t_0^{(\infty,k)}=-k\bar s_k\).
\end{theorem}

We call the constant solution of Theorem~\ref{main}, at which all DR fields vanish, the vacuum. Throughout the paper, the term \emph{normal coordinates} will also refer to the restrictions of the DR normal coordinates to \(\U\). These are \(u^P\) and the \(v_{\nu,k}\) of \eqref{coordsintro}, as explained in Section~\ref{sec:normal}. The latter are the fluxes of the point field, since
\[
 \left.\frac{\partial u^P}{\partial t_0^{(\nu,k)}}\right|_{\U}
 =\dd v_{\nu,k},\qquad k\ge1.
\]
We call \(\frac{\partial}{\partial t_0^{(0,1)}}\) and \(\frac{\partial}{\partial t_0^{(\infty,1)}}\) the first two primary flows. We compute
\[
 \frac{\partial v_{0,1}}{\partial t_0^{(\infty,1)}}=\frac{\partial v_{\infty,1}}{\partial t_0^{(0,1)}}=\Delta \rho,\qquad \rho=Qe^{\Ss u^P}.
\]
Using \(\rho_x=\rho\,\Delta u^P\) and commuting \(\frac{\partial}{\partial t_0^{(\nu,k)}}\) with \(\frac{\partial}{\partial t_0^{(0,1)}}\) and \(\frac{\partial}{\partial t_0^{(\infty,1)}}\), we obtain
\[
\begin{aligned}
 \frac{\partial^2 u^P}{\partial t_0^{(0,1)}\partial t_0^{(\infty,1)}}&=\Delta\big(\rho\,\Delta u^P\big),\\
 \frac{\partial^2 v_{\nu,k}}{\partial t_0^{(0,1)}\partial t_0^{(\infty,1)}}&=\Delta\big(\rho\,\Delta v_{\nu,k}\big),
 \qquad \nu\in\{0,\infty\},\quad k\ge1.
\end{aligned}
\]
This determines the mixed second time derivative of each normal coordinate.

We compare the two pairs of flows by induction on the polynomial degree in the fields and their derivatives. The agreement of their linear terms follows from the three-point calculation, the equation of Proposition~\ref{mixed} and commutativity (Sections~\ref{sec:linearDR} and~\ref{sec:linearLax}). Suppose that the two hierarchies differ in at least one of the first two primary flows, and consider the lowest polynomial degree at which they differ. Comparing the second-order equations in that degree and using commutativity, we show that the corresponding homogeneous components of the differences satisfy the linearized scalar 2D-Toda equation at the vacuum. Lemma~\ref{rigidity} shows that this equation admits no nonzero differential polynomial solutions of polynomial degree at least two. This determines the first two primary flows uniquely. Commutativity with them then determines all higher flows from their action on \(u^P\).

\subsection*{Use of AI} The identification of the two hierarchies proved in this paper has been expected by the author, and probably by a significant part of the community, for some time. The explicit map between the fields of the DR hierarchy and the 2D-Toda Lax fields, based on the comparison of normal coordinates, was conjectured by the author and verified in low genera and for small numbers of marked points several years ago, shortly after the appearance of \cite{TY}. As in \cite{BRZ} for the KP case, proving the identification of the full dispersive hierarchies requires a rigidity result allowing one to characterize them uniquely from a limited amount of information about their flows, corresponding on the geometric side to directly computable intersection numbers. The idea of using the linearization of the second-order scalar 2D-Toda equation to constrain the difference between the first-order evolutionary equations, which provides the required rigidity, was suggested by ChatGPT Astra. AI was also used to draft the text, which reached its present compact form through extensive discussions with AI models and direct revision by the author. Successive versions were subjected to adversarial review by Claude Fable and ChatGPT Astra, leading to a series of minor, mostly stylistic revisions. The author takes full responsibility for both the form and the content of the paper.

\subsection*{Acknowledgements} The author is indebted to A. Buryak, G. Carlet, T. Milanov and H.-H. Tseng for sharing insights and written material on closely related topics. The author is supported by the University of Padova and is affiliated to the INFN under the national project MMNLP and to the INdAM group GNSAGA.

\section{The DR hierarchy of the relative projective line}

\subsection{The relative classes}
All cohomology and intersection numbers have rational coefficients. Let \(V\) be the \(\QQ\)-vector space with basis
\[
 e_1,\quad e_P,\quad e_{\nu,k},
 \qquad \nu\in\{0,\infty\},\quad k\in\mathbb Z\setminus\{0\}.
\]
We write \(e_\alpha\) for any of these basis vectors, called \emph{insertions}, and when \(\alpha=(\nu,k)\) we call it a \emph{relative insertion}. We sum over repeated upper and lower basis indices and reserve the letter \(\beta\) for the degree of maps to \(\PP^1\).
Define the metric \(\eta\) as the symmetric bilinear form on $V$ whose nonzero entries are
\[
 \eta(e_1,e_P)=1,\qquad \eta(e_{\nu,k},e_{\nu,-k})=1.
\]
We denote the entries of the inverse metric by \(\eta^{\alpha\gamma}\).

Fix \(g,n\ge0\) with \(2g-2+n>0\), a degree \(\beta\ge0\), and a list of basis insertions \(e_{\alpha_1},\ldots,e_{\alpha_n} \in V\). For each relative insertion, write \(\alpha_i=(\nu_i,k_i)\). Let \(m_\nu^-\) be the number of relative insertions with \(\nu_i=\nu\) and \(k_i<0\). We say that these data are compatible if
\begin{equation}\label{balance}
 \sum_{i:\nu_i=0}k_i=\beta=\sum_{i:\nu_i=\infty}k_i .
\end{equation}

For compatible data let \(X_{r,s}\) be the root stack of \(\PP^1\) at \(0\) and \(\infty\) of orders \(r\) and \(s\). Its coarse target is \(\PP^1\), and the stabilizers at the two points are \(\mu_r\) and \(\mu_s\). Write \(r_0=r\) and \(r_\infty=s\). Let \(\mathcal K_{r,s}\) be the moduli space of genus \(g\), \(n\)-pointed orbifold stable maps to \(X_{r,s}\) of degree \(\beta\) on the coarse target, with the following conditions on the markings.
\begin{itemize}
\item A marking labelled \(e_1\) or \(e_P\) is untwisted. Its insertion is \(\gamma_i=1\) or \(\gamma_i=[\mathrm{pt}]\) in \(H^*(\PP^1)\), respectively.
\item A marking labelled \(e_{\nu,k}\) has monodromy \(k\bmod r_\nu\) in the cyclic stabilizer at \(\nu\). Its insertion is \(\gamma_i=1\in H^*(\{\nu\})\). For \(r_\nu>|k|\) the age, namely the fractional weight of the stabilizer action on the tangent line, is \(k/r_\nu\) if \(k>0\) and \(1+k/r_\nu\) if \(k<0\).
\end{itemize}
Let \(\ev_i\) denote the evaluation map at the \(i\)-th marking, with values in \(\PP^1\) for an ordinary insertion and in \(\{\nu\}\) for a relative insertion \(e_{\nu,k}\). Let \(\st:\mathcal K_{r,s}\to\M_{g,n}\) forget the map and stabilize the coarse marked domain.

The relative Gromov--Witten classes of \((\PP^1,D)\) with signed contact orders are defined by
\[
 c_{g,n,\beta}(e_{\alpha_1}\otimes\cdots\otimes e_{\alpha_n})
 = [r^0s^0]\!
 \left(
 r^{m_0^-}s^{m_\infty^-}\,
 \st_*\!\left(\prod_{i=1}^{n}\ev_i^*\gamma_i
             \,\cap\, [\mathcal K_{r,s}]^{\mathrm{vir}}\right)
 \right),
\]
where \([r^0s^0]\) denotes the constant term of the expression in parentheses, which is polynomial in \(r,s\) for sufficiently large coprime \(r,s\) by \cite[Corollary 18 and Section 3]{TY}. For incompatible labels we set the class to zero. Extend by multilinearity and put \(c_{g,n}=\sum_{\beta\ge0}Q^\beta c_{g,n,\beta}\).

The relative classes defined above form a partial CohFT: they obey separating gluing with contraction by \(\eta^{-1}\), the unit pullback under forgetting an \(e_1\) marking, and \(c_{0,3}(e_1\otimes\xi\otimes\zeta)=\eta(\xi,\zeta)\) \cite[Section 8, Theorem 42]{TY}. Moreover, for primary invariants in positive degree, insertion of \(e_P\) multiplies the invariant by \(\beta\) \cite[Proposition 24]{TY}.

For nonnegative contact orders the above relative classes agree with the stabilization pushforwards of the ordinary relative virtual classes capped with the evaluation classes. See \cite[Theorem 9]{TY} and \cite[Theorem 1.5 and Remark 1.6]{TYhigher}, and in genus zero \cite[Theorems 2.1--2.2]{ACW}. Notice that, although $D$ is not irreducible, its two components are disjoint and degeneration to their normal bundles allows the comparison theorem for a smooth divisor to be applied independently at each end before gluing \cite[Introduction, footnote 1]{TY}.

For fixed degree and fixed insertions at the original markings, the sum over insertions at a separating node is finite. For each splitting \(\beta=\beta_1+\beta_2\), let \(k_\nu\) be the sum of the contact orders at \(\nu\) on the first component, excluding the node. If \(k_0=k_\infty=\beta_1\), the insertion at the node on this component is either \(e_1\) or \(e_P\). If only \(k_\nu\) differs from \(\beta_1\), then \eqref{balance} forces the insertion \(e_{\nu,\beta_1-k_\nu}\). Otherwise the contribution vanishes.

Define
\[
 \omega(e_1)=0,\qquad \omega(e_P)=1,\qquad
 \omega(e_{\nu,k})=0,\qquad \omega(e_{\nu,-k})=1,
 \qquad \nu\in\{0,\infty\},\quad k\ge1.
\]
If \(W=\sum_i \omega(e_{\alpha_i})\), the complex codimension of \(c_{g,n,\beta}(e_{\alpha_1}\otimes\cdots\otimes e_{\alpha_n})\) is
\begin{equation}\label{vdim}
 g-1+W .
\end{equation}
Indeed, the tangent bundle of \(X_{r,s}\) has degree \(1/r+1/s\), and by \eqref{balance} the ages at \(\nu\) sum to \(\beta/r_\nu+m_\nu^-\). Hence
\[
 \operatorname{vdim}\mathcal K_{r,s}
 =2g-2+n+\beta\Big(\frac1r+\frac1s\Big)-\sum_i\operatorname{age}_i
 =2g-2+n-m_0^--m_\infty^- .
\]
Each insertion of \([\mathrm{pt}]\) lowers the dimension by one, and subtracting from \(\dim\M_{g,n}=3g-3+n\) gives \eqref{vdim}.

\subsection{DR hierarchy and Hamiltonians}\label{sec:fields}
For the definitions of the ring of differential polynomials and the space of local functionals in finite rank, see for instance \cite[Section~2]{BRbih}.
To each basis vector \(e_\alpha\) we associate a dependent variable \(u^\alpha\), called a \emph{field}. Write \(u_i^\alpha=\partial_x^iu^\alpha\), \(i\ge0\), and let \(\dd\) be the derivation determined by \(\dd u_i^\alpha=u_{i+1}^\alpha\). Give \(u_i^\alpha\) differential degree \(i\). We allow formal series in the undifferentiated fields, \(Q\) and \(\eps\). Since there are infinitely many fields, we interpret all series and identities by considering separately the coefficient of each monomial in the fields and their derivatives, as in \cite[Remark~4.7]{BRPixton}. In contractions over basis indices, we require that only finitely many summands contribute to each coefficient. Local functionals are denoted by \(\int f\,dx\), with densities taken modulo spatial derivatives and constants.

Write \(u^\alpha(x)=\sum_{a\in\mathbb Z}p_a^\alpha e^{iax}\) as a formal Fourier expansion. For \(d\ge0\), the local functional \(\gr_{\alpha,d}\) is represented by the Fourier series
\begin{multline}\label{dr}
\sum_{\substack{g,n\ge0\\2g-1+n>0}}
\frac{(-\eps^2)^g}{n!}
\sum_{\alpha_1,\ldots,\alpha_n}\
\sum_{a_1+\cdots+a_n=0}\\
\left(\int_{\M_{g,n+1}}\lambda_g\psi_1^d\,
 \DR_g(0,a_1,\ldots,a_n)\,
 c_{g,n+1}(e_\alpha\otimes e_{\alpha_1}\otimes\cdots\otimes e_{\alpha_n})\right)
 \prod_{i=1}^n p_{a_i}^{\alpha_i} .
\end{multline}
Field-independent terms can be omitted. Here \(\psi_1\) is the class at the distinguished marking on the moduli space of stable curves. The Fourier indices \(a_i\) are independent of the contact orders of the relative insertions. The class \(\lambda_g\DR_g(0,a_1,\ldots,a_n)\) is a homogeneous polynomial of degree \(2g\) in the \(a_i\) \cite[Section 2]{BRquad}, so the coefficient of \(\eps^{2g}\) in \(\gr_{\alpha,d}\) has differential degree \(2g\). The evolutionary equations are
\begin{equation}\label{drflow}
 \frac{\partial u^\mu}{\partial t_d^\alpha}
 =\eta^{\mu\gamma}\dd\frac{\delta\gr_{\alpha,d}}{\delta u^\gamma},\qquad
 \frac{\delta}{\delta u^\gamma}\int f\,dx
 =\sum_{j\ge0}(-\dd)^j\frac{\partial f}{\partial u_j^\gamma}.
\end{equation}
The DR Hamiltonians \eqref{dr} are in involution for \(\eta^{-1}\dd\), and their evolutionary vector fields \eqref{drflow} commute. The flow \(\frac{\partial}{\partial t_0^1}\) coincides with spatial translation. We use the infinite-rank partial CohFT construction of \cite[Section 2]{BRZ}, based on \cite[Theorem 4.1 and Lemma 4.3]{Bur} and \cite[Sections 2--3]{BRquad}, since the gluing sums are finite in each degree \(\beta\). In the formula for \(\gr_{1,0}\), both the DR cycle and the CohFT class are pullbacks under the map forgetting the unit marking, which has DR weight zero, whenever the resulting curve is stable. Thus only the genus zero three-point pairing remains, giving, modulo constants, \(\gr_{1,0}=\int\eta_{\alpha\gamma}u^\alpha u^\gamma/2\,dx\).

\section{Reduction to the point class and negative contact orders}\label{sec:normal}

We assign to \(u_i^\gamma\) the weight \(\omega(e_\gamma)\). Thus \(\U\) is defined by the vanishing of the fields of weight zero.

\begin{proposition}\label{reduction}
In every genus, each monomial of \(\gr_{\alpha,d}\) contains exactly \(1+d+\omega(e_\alpha)\) factors of weight zero. Consequently \(\U\) is invariant under every flow, the flows \(\frac{\partial}{\partial t_d^\alpha}\) with \(d>0\) or \(\omega(e_\alpha)=1\) vanish on \(\U\), and for \(d=\omega(e_\alpha)=0\) the equations \eqref{drflow} for the fields of weight one involve only fields of weight one, even away from \(\U\).
\end{proposition}
\begin{proof}
With \(n\) field insertions, \(\dim\M_{g,n+1}=3g-2+n\). By \eqref{vdim} the integrand in \eqref{dr} has codimension \(g+d+g+\big(g-1+\omega(e_\alpha)+\sum_i\omega(e_{\alpha_i})\big)\). Equating the two gives \(n-\sum_i\omega(e_{\alpha_i})=1+d+\omega(e_\alpha)\). The left-hand side counts factors of weight zero and is unchanged by integration by parts. Since \(\eta^{\mu\gamma}\ne0\) implies \(\omega(e_\gamma)=1-\omega(e_\mu)\), the variational derivative in \eqref{drflow} removes a factor of weight zero precisely when \(\omega(e_\mu)=1\). Thus each monomial in the right-hand side of the equation for \(u^\mu\) contains exactly
\[
  1+d+\omega(e_\alpha)-\omega(e_\mu)
\]
factors of weight zero. This number vanishes precisely when \(d=\omega(e_\alpha)=0\) and \(\omega(e_\mu)=1\), which proves the remaining assertions.
\end{proof}
For \(\frac{\partial}{\partial t_0^\alpha}\) with \(\omega(e_\alpha)=0\), the two insertions of weight zero in the equation for a field \(u^\mu\) of weight one are \(e_\alpha\), indexing the Hamiltonian, and \(e_\gamma\), coming from the variational derivative, with \(\eta^{\mu\gamma}\ne0\). They play the role of the two distinguished markings where the meromorphic differential has nonnegative order in \cite[Section 3]{BRZ}.

\begin{remark}[The Poisson bracket under restriction]
The restriction to \(\U\) does not define a partial CohFT, since the corresponding subspace of \(V\) does not contain the unit and the metric vanishes identically on it.

Nor does the DR Poisson bracket descend to \(\U\). Indeed, two functionals depending only on the fields of weight one have zero bracket, whereas adding to either functional a term linear in the fields of weight zero can change the restriction of their bracket to \(\U\).

Carlet's Poisson tensors \cite{Carlet} can nevertheless be transported to \(\U\) via \eqref{mapintro}. Their geometric interpretation in the relative theory remains an open question.
\end{remark}

Throughout the rest of this section we restrict to \(\U\).

\subsection{The normal coordinates}
In the terminology of \cite[Sections 3.5 and 7.2]{BDGRtau}, the normal coordinates for the DR tau-structure with lower indices are the densities \(h^{\mathrm{DR}}_{\alpha,-1}\). The formula \(h^{\mathrm{DR}}_{\alpha,-1}=\delta\gr_{\alpha,0}/\delta u^1\) of \cite[Section 4.1]{BDGRtau} applies here in each degree \(\beta\), using the infinite-rank DR construction of \cite[Section 2]{BRZ} and the finiteness of the contractions in \eqref{balance}. In particular \(v_{\nu,k}=\left.h^{\mathrm{DR}}_{(\nu,k),-1}\right|_{\U}\). Raising the index by \(\widetilde u^\mu=\sum_\alpha\eta^{\mu\alpha}h^{\mathrm{DR}}_{\alpha,-1}\), we obtain
\[
  \left.\widetilde u^{0,-k}\right|_{\U}=v_{0,k},\qquad
  \left.\widetilde u^{\infty,-k}\right|_{\U}=v_{\infty,k},\qquad
  \left.\widetilde u^P\right|_{\U}=u^P,
\]
where the last equality follows from the explicit formula for the Hamiltonian \(\gr_{1,0}\). We call their 2D-Toda counterparts \emph{residue coordinates}.

By \eqref{dr}, the term of \(\delta\gr_{\alpha,0}/\delta u^\gamma\) multiplying \(e^{i(\sum_ja_j)x}\prod_{j=1}^mp_{a_j}^{\alpha_j}\) is, with summation over ordered tuples \(((\alpha_1,a_1),\ldots,(\alpha_m,a_m))\),
\begin{equation}\label{fourierflux}
 \sum_{\substack{g\ge0\\2g+m>0}}\frac{(-\eps^2)^g}{m!}\int_{\M_{g,m+2}}\lambda_g\,
 \DR_g\Big(0,-\sum_ja_j,a_1,\ldots,a_m\Big)\,
 c_{g,m+2}\big(e_\alpha\otimes e_\gamma\otimes e_{\alpha_1}\otimes\cdots\otimes e_{\alpha_m}\big).
\end{equation}
Indeed \(\delta\gr_{\alpha,0}/\delta u^\gamma=\sum_be^{ibx}\,\partial\gr_{\alpha,0}/\partial p^\gamma_{-b}\), and the symmetry of \eqref{dr} in its \(n=m+1\) field insertions changes \(1/(m+1)!\) to \(1/m!\).

\begin{lemma}\label{normal}
For \(\nu\in\{0,\infty\}\) and \(k\ge1\), the coordinate \(v_{\nu,k}\) is a differential polynomial in the \(u^{\nu,-i}\), \(i\ge1\). Every monomial is a product of jets of \(u^{\nu,-i_1},\ldots,u^{\nu,-i_m}\) with \(i_1+\cdots+i_m=k\). Specifying also the linear term, we then have
\[
 v_{\nu,k}=S(k\eps\dd)u^{\nu,-k}+
      \text{terms involving only the jets of \(u^{\nu,-i},\ i<k\)}.
\]
Moreover,
\[
 v_{\nu,k}-u^{\nu,-k}\in\operatorname{Im}\dd^2,\qquad
 \left.v_{\nu,k}\right|_{\eps=0}=u^{\nu,-k}.
\]
\end{lemma}
\begin{proof}
We prove the assertions for \(\nu=0\). By \eqref{coordsintro}, \(v_{0,k}\) is the restriction to \(\U\) of \(\delta\gr_{(0,k),0}/\delta u^1\). Thus in \eqref{fourierflux} we have \(e_\alpha=e_{0,k}\), \(e_\gamma=e_1\), and the remaining insertions are \(e_P\) or of negative contact order. By \eqref{balance} at \(\infty\) we get \(\beta\le0\), hence \(\beta=0\), there are no insertions at \(\infty\), and the insertions at \(0\) are \(e_{0,-i_1},\ldots,e_{0,-i_m}\) with \(i_1+\cdots+i_m=k\). A stable map of degree zero with a relative marking at \(0\) is constant with image \(0\), so \(\ev^*[\mathrm{pt}]=0\) and there are no insertions of \(e_P\) either. Hence \(v_{0,k}\) is a differential polynomial in the \(u^{0,-i}\) of total contact order \(-k\), and for \(m\ge2\) all the \(i_j\) are smaller than \(k\).

For the linear term we use the following identity. Let \(a_1,\ldots,a_n\in\mathbb Z\) have sum zero and exactly one negative entry, and set \(e_{0,0}=e_1\). Since the maps have degree zero and image \(0\), they factor through \(B\mu_r\). Their virtual class is given by the top Chern class of \(-R^\bullet\pi_*\mathcal L\), where \(\pi\) is the universal curve and \(\mathcal L\) is the universal \(r\)-th root of the trivial line bundle with monodromies \(a_i\bmod r\) (see \cite[Section~2.4, p.~249, and Remark~2]{JPPZ}). Since \(\mathcal L\) has degree zero and the ages sum to one, orbifold Riemann--Roch gives \(\operatorname{rk}(-R^\bullet\pi_*\mathcal L)=g-1+1=g\). Hence
\begin{equation}\label{three}
\begin{aligned}
 c_{g,n,0}\left(\bigotimes_{i=1}^n e_{0,a_i}\right)
 &=[r^0]\left(r\,\st_*c_g(-R^\bullet\pi_*\mathcal L)\right)\\
 &=\DR_g(a_1,\ldots,a_n),
\end{aligned}
\end{equation}
where the last equality follows from \cite[eq.~(29)]{JPPZ}.

Applying \eqref{three} with \((a_1,a_2,a_3)=(k,0,-k)\) in \eqref{fourierflux}, we find that the coefficient of \(e^{iax}p_a^{(0,-k)}\) in \(v_{0,k}\) is
\[
 \sum_{g\ge0}(-\eps^2)^g\int_{\M_{g,3}}\lambda_g\DR_g(0,-a,a)\DR_g(k,0,-k).
\]
We use the three-point integral of \cite[Theorem 2.1]{BRquad} in the form
\begin{equation}\label{quadratic}
 \int_{\M_{g,3}}\lambda_g\DR_g(\sigma_1,\sigma_2,\sigma_3)\DR_g(c_1,c_2,c_3)
 =\frac{(\sigma_1c_2-\sigma_2c_1)^{2g}}{2^{2g}(2g+1)!},
 \qquad \sum \sigma_i=\sum c_i=0.
\end{equation}
Here \(\sigma_1c_2-\sigma_2c_1=ak\), and since \(S(z)=\sum_{g\ge0}z^{2g}/(2^{2g}(2g+1)!)\) the sum over \(g\) is \(S(ik\eps a)\), the symbol of \(S(k\eps\dd)\). This proves the claimed formula for the linear term.

The same argument applies at \(\infty\). For the remaining assertions we recall the argument of \cite[Lemma~7.1(2)]{BDGRtau}. Put \(a=\sum_{j=1}^m a_j\) and let \(\pi_2:\M_{g,m+2}\to\M_{g,m+1}\) forget the second marking whenever the target is stable. In \eqref{fourierflux} this marking carries the unit, so both the relative class and \(\lambda_g\) are pullbacks under \(\pi_2\). Thus the projection formula replaces the DR cycle by its pushforward. In genus zero this pushforward vanishes since \(\DR_0=1\), leaving only the three-point term \(u^{\nu,-k}\). For \(g,m\ge1\), by \cite[Lemma~5.1]{BDGRtau},
\[
 \left.(\pi_2)_*\DR_g(0,-a,a_1,\ldots,a_m)\right|_{\mathcal M^{\mathrm{ct}}_{g,m+1}}
 =a^2 P_g(a_1,\ldots,a_m),
\]
where \(P_g\) is a polynomial with coefficients in the cohomology of the compact type locus. Since \(\lambda_g\) vanishes on the complement of this locus, the corresponding integrals in \eqref{fourierflux} are divisible by \(a^2\) as well. This proves \(v_{\nu,k}-u^{\nu,-k}\in\operatorname{Im}\dd^2\).
\end{proof}
Since \(S(k\eps\dd)=1+O(\eps^2)\), we can recover the fields \(u^{\nu,-k}\) successively in \(k\), order by order in \(\eps\). If we assign to \(v_{\nu,k}\) the contact order \(-k\), these changes of coordinates preserve the total contact order and the differential grading (with \(\deg\eps=-1\)) and do not mix the fields corresponding to \(0\) and \(\infty\).

\subsection{Evolution of the point field and the scalar 2D-Toda equation}
By \eqref{drflow} and \eqref{coordsintro},
\begin{equation}\label{dru}
 \frac{\partial u^P}{\partial t_0^{(\nu,k)}}=\dd v_{\nu,k},\qquad \nu\in\{0,\infty\},\quad k\ge1.
\end{equation}

\begin{proposition}\label{mixed}
We have
\begin{equation}\label{low}
 \frac{\partial v_{0,1}}{\partial t_0^{(\infty,1)}}
 =\frac{\partial v_{\infty,1}}{\partial t_0^{(0,1)}}
 =\Delta \rho,\qquad \rho=Qe^{\Ss u^P}.
\end{equation}
\end{proposition}
\begin{proof}
By symmetry and Lemma~\ref{normal}, since \(v_{\nu,1}=\Ss u^{\nu,-1}\), it suffices to show that, up to an additive constant,
\[
 \left.\frac{\delta\gr_{(0,1),0}}{\delta u^{\infty,1}}\right|_{\U}=Qe^{\Ss u^P}.
\]
By \eqref{balance} only degrees zero and one are possible in \eqref{fourierflux}. A constant map cannot meet both relative points, and in degree one all remaining insertions must be \(e_P\). Since there are no negative contact orders, we can use ordinary relative Gromov--Witten theory.

For \(m\ge1\) represent the point insertions by distinct points and degenerate the target into a chain of \(m\) rational curves, one point on each. In degree one each gluing profile is \((1)\), with multiplicity and automorphism factor one. The source over each component is connected. Indeed, any additional connected component would have degree zero and hence be contracted to a point away from the relative divisor, so it could not be joined to the rest of the source. Rigidification \cite[Section 1.5.3, Lemma 2]{MP} at the point insertion on each component gives the rubber class, which stabilizes to \(\DR_{g_j}(1,0,-1)\).

Put \(\sigma_j=\sum_{\ell<j}a_\ell\). By the degeneration formula \cite{Li,MP} and separating gluing for \(\lambda_g\) and the DR cycle in \eqref{fourierflux} \cite[after eq.~(2.7)]{BRquad}, we obtain
\[
\begin{aligned}
 &\int_{\M_{g,m+2}}\lambda_g\DR_g\Big(0,-\sum_j a_j,a_1,\ldots,a_m\Big)
 c_{g,m+2,1}(e_{0,1}\otimes e_{\infty,1}\otimes e_P^{\otimes m})\\
 &\quad=\sum_{g_1+\cdots+g_m=g}\prod_{j=1}^m
 \int_{\M_{g_j,3}}\lambda_{g_j}\DR_{g_j}(1,0,-1)
 \DR_{g_j}(\sigma_j,a_j,-\sigma_j-a_j).
\end{aligned}
\]
The determinant in \eqref{quadratic} is \(-a_j\), independently of \(\sigma_j\). Hence summing the \(j\)-th integral over \(g_j\) with weight \((-\eps^2)^{g_j}\) gives \(S(i\eps a_j)\). Substituting in \eqref{fourierflux} gives \(Q\sum_{m\ge1}(\Ss u^P)^m/m!=\rho-Q\), as required.
\end{proof}

This gives the scalar 2D-Toda equation
\begin{equation}\label{scalar}
 \frac{\partial^2 \log(\rho/Q)}{\partial t_0^{(0,1)}\partial t_0^{(\infty,1)}}=\Delta^2\rho .
\end{equation}
Indeed,
\[
 \frac{\partial^2 u^P}{\partial t_0^{(0,1)}\partial t_0^{(\infty,1)}}=\dd\Delta\rho.
\]
Applying \(\Ss\) and using \(\log(\rho/Q)=\Ss u^P\) gives \eqref{scalar}.

In fact, by \eqref{dru} and commutativity, \eqref{scalar} is equivalent to \eqref{low}. To recover \eqref{low}, apply \(\Ss^{-1}\) to \eqref{scalar} and cancel \(\dd\), since all three expressions in \eqref{low} vanish at the vacuum.

\subsection{Linear terms of the first two primary flows}\label{sec:linearDR}
In addition to the differential degree and the weight \(\omega\), we use the \emph{polynomial degree}, defined by
\[
 \deg_{\mathrm{pol}}u_i^\alpha=1,\qquad
 \deg_{\mathrm{pol}}\eps=\deg_{\mathrm{pol}}Q=0.
\]
We denote by \(O(2)\) terms of polynomial degree at least two. Put \(\Ss_k=S(k\eps\dd)\).

\begin{lemma}\label{support}
For \(k\ge1\) one has
\begin{equation}\label{linearG}
 \frac{\partial u^{0,-k}}{\partial t_0^{(0,1)}}=\Delta u^{0,-k-1}+O(2),\qquad \frac{\partial u^{\infty,-k}}{\partial t_0^{(\infty,1)}}=\Delta u^{\infty,-k-1}+O(2).
\end{equation}
\end{lemma}
\begin{proof}
For \(\frac{\partial u^{0,-k}}{\partial t_0^{(0,1)}}\) the two distinguished insertions in \eqref{fourierflux} are \(e_{0,1},e_{0,k}\). As in the first paragraph of the proof of Lemma~\ref{normal}, the degree is zero and the remaining insertions have negative contact orders at \(0\) summing to \(-k-1\). The linear term corresponds to a single insertion \(e_{0,-k-1}\). By \eqref{three},
\[
 c_{g,3,0}(e_{0,1}\otimes e_{0,k}\otimes e_{0,-k-1})=\DR_g(1,k,-k-1).
\]
The two lists of weights in \eqref{quadratic} are \((0,-a,a)\) and \((1,k,-k-1)\), with determinant \(a\). Thus the flux has linear term \(\Ss u^{0,-k-1}\). This gives the first equation in \eqref{linearG}, and the second follows by symmetry.
\end{proof}

To write the linear terms of the first two primary flows as shifts of a single index, we introduce the variables
\begin{equation}\label{bfields}
 b_0=u^P,\qquad b_k=\Ss_k^{-1}v_{0,k},\qquad
 b_{-k}=Q^{-k}\Ss_k^{-1}v_{\infty,k},\quad k\ge1.
\end{equation}
These linear changes of variables are invertible after inverting \(Q\). By Lemma~\ref{normal},
\[
 b_k=u^{0,-k}+O(2),\qquad b_{-k}=Q^{-k}u^{\infty,-k}+O(2),\qquad k\ge1.
\]
We claim that the first two primary DR flows satisfy
\begin{equation}\label{halves}
 \frac{\partial b_i}{\partial t_0^{(0,1)}}=\Delta b_{i+1}+O(2),\qquad
 \frac{\partial b_i}{\partial t_0^{(\infty,1)}}=Q\Delta b_{i-1}+O(2),\qquad i\in\mathbb Z.
\end{equation}
Both flows vanish at the vacuum, so neither derivation lowers polynomial degree. By \eqref{linearG}, the first equation holds for \(i>0\) and the second for \(i<0\), where the factor \(Q\) comes from the rescaling in \eqref{bfields}. At \(i=0\) both equations follow from \(\partial u^P/\partial t_0^{(\nu,1)}=\dd v_{\nu,1}\), since \(v_{0,1}=\Ss b_1\) and \(v_{\infty,1}=Q\Ss b_{-1}\). Finally, substituting these expressions and \(\rho=Q+Q\Ss b_0+O(2)\) in \eqref{low} gives
\[
 Q\Ss\frac{\partial b_{-1}}{\partial t_0^{(0,1)}}
 =\Ss\frac{\partial b_1}{\partial t_0^{(\infty,1)}}
 =Q\Ss\Delta b_0+O(2).
\]
This proves the first equation at \(i=-1\) and the second at \(i=1\).

We prove the remaining cases by commutativity. If the second equation holds at \(i\ge1\), then modulo \(O(2)\) we have
\[
 \Delta\frac{\partial b_{i+1}}{\partial t_0^{(\infty,1)}}
 =\frac{\partial^2 b_i}{\partial t_0^{(\infty,1)}\partial t_0^{(0,1)}}
 =\frac{\partial^2 b_i}{\partial t_0^{(0,1)}\partial t_0^{(\infty,1)}}
 =Q\Delta\frac{\partial b_{i-1}}{\partial t_0^{(0,1)}}
 =Q\Delta^2 b_i.
\]
Since \(\Delta=\dd\Ss\) is injective on linear expressions, this proves the second equation at \(i+1\). Similarly, if the first equation holds at \(i\le-1\), commutativity gives \(Q\Delta\,\partial b_{i-1}/\partial t_0^{(0,1)}=Q\Delta^2 b_i\) modulo \(O(2)\), proving it at \(i-1\).

\section{The 2D-Toda hierarchy}\label{sec:lax}

Recall that the Lax operators of the 2D-Toda hierarchy are the formal difference operators
\[
 L=\LL+\sum_{i\le0}\ell_i\LL^i,\qquad
 \bar L=\rho\LL^{-1}+\sum_{i\ge0}\bar\ell_i\LL^i,\qquad
 \LL=e^{\eps\dd}.
\]
The coefficients \(\rho\), \(\ell_i\) for \(i\le0\) and \(\bar\ell_i\) for \(i\ge0\) are the dependent variables of the hierarchy.
The product of difference operators is defined by
\((a\LL^i)(b\LL^j)=a(\LL^i b)\LL^{i+j}\), where
\(\LL^i b=e^{i\eps\dd}b\). Here \(i\) is an integer exponent.
For \(C=\sum_m C_m\LL^m\) put \(C_+=\sum_{m\ge0}C_m\LL^m\),
\(C_-=\sum_{m<0}C_m\LL^m\), and \(\res C=C_0\).
For \(M=L,\bar L\) the 2D-Toda equations are \cite{Carlet}
\begin{equation}\label{toda}
 \eps\,\partial_{s_k}M=[(L^k)_+,M],\qquad
 \eps\,\partial_{\bar s_k}M=[(\bar L^k)_-,M],\qquad k\ge1 .
\end{equation}
The operators \((L^k)_+\) and \((\bar L^k)_-\) have finitely many terms, so every coefficient of the commutators is well defined. Each commutator is divisible by \(\eps\), since at \(\eps=0\) the shift acts trivially on the coefficients. In anticipation of Theorem~\ref{main}, we use the notation of the geometric flows for the corresponding 2D-Toda derivations and set
\[
 \frac{\partial}{\partial t_0^{(0,k)}}=\tfrac1k\partial_{s_k},\qquad
 \frac{\partial}{\partial t_0^{(\infty,k)}}=-\tfrac1k\partial_{\bar s_k}.
\]
These derivations commute by the zero-curvature equations of \cite[Proposition~1]{Carlet}, with the time derivatives rescaled as in \eqref{toda}.

\subsection{The residue coordinates}
On the 2D-Toda side set
\begin{equation}\label{laxcoords}
 u^P=\Ss^{-1}\log(\rho/Q),\qquad
 v_{0,k}=\frac{\LL^{-1/2}}{k}\res L^k,\qquad
 v_{\infty,k}=\frac{\LL^{-1/2}}{k}\res\bar L^k .
\end{equation}
We consider differential polynomials in the fields \(u^P,v_{0,k},v_{\infty,k}\), allowing formal power series in the undifferentiated fields and in \(\eps\), with coefficients in \(\QQ((Q))\). In particular \(\rho\) is invertible, since its constant term is \(Q\). The inverses of shifts and of \(\Ss\) are understood as formal differential operators. All calculations below are finite for a fixed component, power of \(\eps\), and monomial in the undifferentiated fields.

\begin{lemma}\label{laxinverse}
Equations \eqref{laxcoords} determine both Lax operators uniquely. The coefficient \(\ell_{1-k}\) depends only on the jets of \(v_{0,1},\ldots,v_{0,k}\), and \(\bar\ell_{k-1}\) depends only on the jets of \(u^P,v_{\infty,1},\ldots,v_{\infty,k}\).
\end{lemma}
\begin{proof}
Expand \(L^k\) as a sum of products of \(k\) terms \(\ell_i\LL^i\) of \(L\) (with \(\ell_1=1\)). A product contributing to \(\res L^k\) has exponents summing to zero, so it cannot contain an exponent smaller than \(1-k\). If it contains \(1-k\), all the other exponents equal one. The contribution of these products to \(\res L^k\) is
\((1+\LL+\cdots+\LL^{k-1})\ell_{1-k}\). At \(\eps=0\) this operator is multiplication by \(k\). Solving for \(\ell_{1-k}\) is therefore possible at each \(k\). Similarly the only products in \(\res\bar L^k\) containing \(\bar\ell_{k-1}\) have all other exponents equal to \(-1\). Their sum is a linear difference operator on \(\bar\ell_{k-1}\) whose coefficient at \(\eps=0\) is multiplication by \(k(Qe^{u^P})^{k-1}\). If \(D=D_0+O(\eps)\) is either of these linear operators, solving \(D a=b\) determines the coefficient of \(\eps^p\) in \(a\) by applying \(D_0^{-1}\) after subtracting the known lower-order terms. Induction on \(k\) proves the assertion. Finally \(\rho=Q\exp(\Ss u^P)\) inverts the first equation.
\end{proof}

\subsection{Evolution of the point field and the scalar 2D-Toda equation}
For a difference operator \(C\) write \((C)_m\) for its coefficient of \(\LL^m\). If \(D\) has nonnegative powers only, the coefficient of \(\LL^{-1}\) in \([D,\bar L]\) is \(\rho(1-\LL^{-1})D_0\). Since \([(\bar L^k)_-,\bar L]=-[(\bar L^k)_+,\bar L]\), we get
\[
 \eps\,\partial_{s_k}\log\rho=(1-\LL^{-1})\res L^k,\qquad
 \eps\,\partial_{\bar s_k}\log\rho=-(1-\LL^{-1})\res\bar L^k .
\]
Using \((1-\LL^{-1})/\eps=\dd\Ss\LL^{-1/2}\) and \eqref{laxcoords}, this gives
\begin{equation}\label{laxu}
 \frac{\partial u^P}{\partial t_0^{(0,k)}}=\dd v_{0,k},\qquad \frac{\partial u^P}{\partial t_0^{(\infty,k)}}=\dd v_{\infty,k},\qquad k\ge1,
\end{equation}
which coincides with equation~\eqref{dru}.

Any change of coordinates intertwining the two hierarchies, preserving the vacuum and identifying the point fields and the primary times must identify the coordinates \(v_{\nu,k}\). Indeed, by \eqref{dru} and \eqref{laxu} their spatial derivatives agree, and the coordinates vanish at the vacuum. By Lemma~\ref{laxinverse}, the only possible change of coordinates is therefore \eqref{mapintro}.

Taking the coefficient of \(\LL^0\) in the first two Lax flows gives \(\eps \frac{\partial \bar\ell_0}{\partial t_0^{(0,1)}}=(\LL-1)\rho\) and \(\eps \frac{\partial \ell_0}{\partial t_0^{(\infty,1)}}=(\LL-1)\rho\). Since \(v_{0,1}=\LL^{-1/2}\ell_0\), \(v_{\infty,1}=\LL^{-1/2}\bar\ell_0\) and \(\LL^{-1/2}(\LL-1)/\eps=\dd\Ss\), we obtain
\[
 \frac{\partial v_{0,1}}{\partial t_0^{(\infty,1)}}
 =\frac{\partial v_{\infty,1}}{\partial t_0^{(0,1)}}
 =\Delta \rho,\qquad \rho=Qe^{\Ss u^P},
\]
which coincides with equation~\eqref{low}. In particular, we recover the scalar 2D-Toda equation~\eqref{scalar}.

\subsection{Linear terms of the first two primary flows}\label{sec:linearLax}
Define \(b_i\) by \eqref{bfields}, now using the residue coordinates \eqref{laxcoords}. For \(k\ge1\) we have
\begin{equation}\label{linearX}
 b_k=\LL^{k/2-1}\Ss^{-1}\ell_{1-k}+O(2),\qquad
 b_{-k}=Q^{-1}\LL^{-k/2}\Ss^{-1}\bar\ell_{k-1}+O(2).
\end{equation}
Indeed, by the expansion of the residues in the proof of Lemma~\ref{laxinverse}, the linear parts of the two residues are
\[
 \sum_{j=0}^{k-1}\LL^j\ell_{1-k},\qquad
 Q^{k-1}\sum_{j=0}^{k-1}\LL^{-j}\bar\ell_{k-1}.
\]
The term of \(\bar L^k\) linear in \(\rho-Q\) at the vacuum is proportional to \(\LL^{-k}\) and contributes nothing to the residue. Now use
\(\sum_{j=0}^{k-1}\LL^{\pm j}=k\LL^{\pm(k-1)/2}\Ss_k\Ss^{-1}\) in \eqref{laxcoords}.

The linear terms of the Lax equations for \(k\ge1\) are
\[
 \eps \frac{\partial \ell_{1-k}}{\partial t_0^{(0,1)}}=(\LL-1)\ell_{-k}+O(2),\qquad
 \eps \frac{\partial \bar\ell_{k-1}}{\partial t_0^{(\infty,1)}}=Q(1-\LL^{-1})\bar\ell_k+O(2).
\]
They come from commuting with \(\LL\) and \(-Q\LL^{-1}\), respectively, at the indicated exponents. Substituting \eqref{linearX} gives \(\partial b_i/\partial t_0^{(0,1)}=\Delta b_{i+1}+O(2)\) for \(i>0\) and \(\partial b_i/\partial t_0^{(\infty,1)}=Q\Delta b_{i-1}+O(2)\) for \(i<0\). As in Section~\ref{sec:linearDR}, the equations for the point field give both identities at \(i=0\), and the calculation in the preceding subsection gives the first at \(i=-1\) and the second at \(i=1\). Since the two Lax flows commute and vanish at the vacuum, the same induction gives
\[
 \frac{\partial b_i}{\partial t_0^{(0,1)}}=\Delta b_{i+1}+O(2),\qquad
 \frac{\partial b_i}{\partial t_0^{(\infty,1)}}=Q\Delta b_{i-1}+O(2),\qquad i\in\mathbb Z,
\]
which coincides with equation~\eqref{halves}.

\section{The identification of the two hierarchies}\label{sec:unique}

We now identify the coordinates \(u^P,v_{0,k},v_{\infty,k}\), \(k\ge1\), of the two hierarchies, together with all their spatial derivatives. Equivalently, we identify the variables \(b_i\), \(i\in\mathbb Z\), defined in \eqref{bfields}.

It remains to prove that the corresponding evolutionary derivations coincide. For this we use only the point field equations \eqref{dru} and \eqref{laxu}, the identities \eqref{low} and \eqref{halves} established for both hierarchies, and commutativity with the first two primary flows.

For each polynomial degree and each power of \(\eps\), we consider only polynomials in finitely many jets, with coefficients in \(\QQ((Q))\). By scalars we mean formal power series in \(\eps\) with coefficients in \(\QQ((Q))\). Each component of our flows satisfies the finiteness condition. Indeed, for a reduced DR flow the two distinguished insertions in \eqref{fourierflux} bound the sum of the absolute values of the negative contact orders by \eqref{balance}, and the differential degree bounds the jet orders. For the Lax flows this follows from Lemma~\ref{laxinverse} and the finiteness of the two projections in \eqref{toda}.

The right-hand sides of all the flows of both hierarchies have vanishing constant term, by \eqref{drflow} and the Lax equations \eqref{toda}, respectively. Consequently, none of these derivations lowers polynomial degree. A differential polynomial with vanishing spatial derivative is a scalar, as is seen by inspecting the highest jets. The same holds for \(\Delta=\dd\Ss\) since \(\Ss\) is invertible.

\begin{lemma}\label{linearized}
In both hierarchies one has
\begin{equation}\label{wave}
 \frac{\partial^2 a}{\partial t_0^{(0,1)}\partial t_0^{(\infty,1)}}=\Delta(\rho\,\Delta a),\qquad
 \rho=Qe^{\Ss u^P},\qquad a\in\{u^P,v_{0,k},v_{\infty,k}:k\ge1\}.
\end{equation}
\end{lemma}
\begin{proof}
Combining \(\partial u^P/\partial t_0^{(0,1)}=\dd v_{0,1}\) with \eqref{low} gives, in both hierarchies,
\[
 \frac{\partial^2 u^P}{\partial t_0^{(0,1)}\partial t_0^{(\infty,1)}}=\dd\Delta \rho.
\]
Since \(\rho_x=\rho\Delta u^P\), this proves \eqref{wave} for \(a=u^P\). Differentiating the displayed equation with respect to \(t_0^{(\nu,k)}\) and using commutativity and \(\partial u^P/\partial t_0^{(\nu,k)}=\dd v_{\nu,k}\), we obtain
\[
 \dd\frac{\partial^2 v_{\nu,k}}{\partial t_0^{(0,1)}\partial t_0^{(\infty,1)}}
 =\dd\Delta\left(\rho\,\Ss\frac{\partial u^P}{\partial t_0^{(\nu,k)}}\right)
 =\dd\Delta(\rho\,\Delta v_{\nu,k}).
\]
We may cancel \(\dd\) since both expressions to which it is applied vanish at the vacuum.
\end{proof}

For either hierarchy, let \(A\) and \(B\) be the evolutionary vector fields defined by the first equality in each formula below.
\begin{equation}\label{shifts}
 Ab_i=\left[\frac{\partial b_i}{\partial t_0^{(0,1)}}\right]_1=\Delta b_{i+1},\qquad
 Bb_i=\left[\frac{\partial b_i}{\partial t_0^{(\infty,1)}}\right]_1=Q\Delta b_{i-1},
 \qquad i\in\mathbb Z.
\end{equation}
Here \([\,\cdot\,]_d\) denotes the homogeneous component of polynomial degree \(d\), and the second equalities follow from \eqref{halves}. These formulas determine the action of \(A\) and \(B\) on all differential polynomials by the Leibniz rule and commutation with \(\dd\).

\begin{lemma}\label{rigidity}
Let \(A,B\) be given by \eqref{shifts}. Let \(f\) be a formal series in \(\eps\) whose coefficients are polynomials over \(\QQ((Q))\) in finitely many jets of the \(b_i\) at each order. If \(f\) is homogeneous of polynomial degree \(d\ge2\) and
\begin{equation}\label{homwave}
 AB f=Q\Delta^2 f,
\end{equation}
then \(f=0\).
\end{lemma}
\begin{proof}
If \(f\ne0\), take its first nonzero coefficient in \(\eps\), denoted by \(h\). Then \(A_0B_0h=Q\dd^2 h\), where \(A_0b_i=b_{i+1,x}\), \(B_0b_i=Qb_{i-1,x}\). Write \(b_i^{(s)}=\dd^s b_i\). The kernel of \(B_0\) consists of scalars. Indeed, if \(m\) is the smallest field index in a nonconstant polynomial \(P\), the coefficient of \(b_{m-1}^{(s+1)}\) in \(B_0P\) is \(Q\,\partial P/\partial b_m^{(s)}\).

Now let \(M\) be the largest field index in \(h\). The coefficient of \(b_{M+1}^{(s+1)}\) in the equation for \(h\) gives
\[
  0=\frac{\partial(B_0 h)}{\partial b_M^{(s)}}
    = B_0\left(\frac{\partial h}{\partial b_M^{(s)}}\right).
\]
Indeed, when acting on differential polynomials involving only the fields \(b_i\) with \(i\le M\), we have
\[
 B_0=Q\sum_{i\le M}\sum_{s\ge0}b_{i-1}^{(s+1)}\frac{\partial}{\partial b_i^{(s)}}.
\]
Its coefficients are independent of the jets of \(b_M\), so \(B_0\) commutes with \(\partial/\partial b_M^{(s)}\) on such differential polynomials. Thus \(\partial h/\partial b_M^{(s)}\) is a scalar for every \(s\). Since it is homogeneous of degree \(d-1>0\), it vanishes, contradicting the choice of \(M\).
\end{proof}

\begin{proof}[Proof of Theorem~\ref{main}]
The assertions concerning the reduction follow from Section~\ref{sec:fields} and Proposition~\ref{reduction}, and the invertibility of the change of coordinates follows from Lemmas~\ref{normal} and~\ref{laxinverse}. It remains to identify the flows of the two hierarchies.

Throughout this proof, for \(\nu\in\{0,\infty\}\) and \(k\ge1\), denote by \(D_{\nu,k}\) and \(\widehat D_{\nu,k}\) the derivations \(\frac{\partial}{\partial t_0^{(\nu,k)}}\) of the reduced DR hierarchy and the 2D-Toda hierarchy, respectively. We prove that \(D_{\nu,k}=\widehat D_{\nu,k}\) for all \(\nu,k\).

We first consider \(k=1\). By \eqref{shifts}, \(D_{0,1}\) and \(\widehat D_{0,1}\) have the same linear part \(A\), and \(D_{\infty,1}\) and \(\widehat D_{\infty,1}\) have the same linear part \(B\). Suppose the two hierarchies differ in at least one of these flows. Let \(d\ge2\) be the least polynomial degree at which they differ and put
\[
 F_i=\big[(D_{0,1}-\widehat D_{0,1})b_i\big]_d,\qquad
 G_i=\big[(D_{\infty,1}-\widehat D_{\infty,1})b_i\big]_d,\qquad i\in\mathbb Z.
\]
By \eqref{wave}, the two hierarchies give the same mixed second derivatives of \(u^P,v_{0,k},v_{\infty,k}\), hence also of each \(b_i\) by linearity and commutation with \(\dd\). Here the operators in \eqref{bfields} act on the entire right-hand side of \eqref{wave}, including the factor \(\rho\).

Thus
\[
 0=D_{0,1}D_{\infty,1} b_i-\widehat D_{0,1}\widehat D_{\infty,1} b_i
 =D_{0,1}\big((D_{\infty,1}-\widehat D_{\infty,1})b_i\big)
  +(D_{0,1}-\widehat D_{0,1})(\widehat D_{\infty,1} b_i).
\]
Since \((D_{\infty,1}-\widehat D_{\infty,1})b_i\) starts in degree at least \(d\) and its degree-\(d\) part is \(G_i\), only the linear part \(A\) of \(D_{0,1}\) contributes in degree \(d\) to the first term. Thus
\[
 \big[D_{0,1}\big((D_{\infty,1}-\widehat D_{\infty,1})b_i\big)\big]_d=AG_i.
\]
For the second term, observe that \(D_{0,1}-\widehat D_{0,1}\) increases polynomial degree by at least \(d-1\). Indeed, by the Leibniz rule it replaces one jet in each monomial by an expression of degree at least \(d\). Hence only the linear term \(Q\Delta b_{i-1}\) of \(\widehat D_{\infty,1} b_i\) contributes, and since both derivations commute with \(\Delta\), we get
\[
 \big[(D_{0,1}-\widehat D_{0,1})(\widehat D_{\infty,1} b_i)\big]_d
 =Q\Delta\big[(D_{0,1}-\widehat D_{0,1})b_{i-1}\big]_d
 =Q\Delta F_{i-1}.
\]
Adding the two contributions and repeating the calculation with the order of differentiation reversed gives
\begin{equation}\label{differences}
 A G_i+Q\Delta F_{i-1}=0,\qquad
 B F_i+\Delta G_{i+1}=0 .
\end{equation}
Apply \(A\) to the second equation of \eqref{differences} and use the first at \(i+1\). We obtain \(AB F_i=Q\Delta^2 F_i\). Lemma~\ref{rigidity} gives \(F_i=0\) for all \(i\), and then \(\Delta G_{i+1}=0\) gives \(G_{i+1}=0\). This contradicts the choice of \(d\).

Fix now \(\nu\in\{0,\infty\}\) and \(k\ge2\). By \eqref{dru} and \eqref{laxu},
\[
 D_{\nu,k}b_0=\dd v_{\nu,k}=\widehat D_{\nu,k}b_0.
\]
Since \(D_{\mu,1}=\widehat D_{\mu,1}\) for \(\mu=0,\infty\), commutativity within each hierarchy gives
\[
 [D_{\mu,1},D_{\nu,k}-\widehat D_{\nu,k}]
 =[D_{\mu,1},D_{\nu,k}]-[\widehat D_{\mu,1},\widehat D_{\nu,k}]=0.
\]
Suppose \(D_{\nu,k}\ne\widehat D_{\nu,k}\). Let \(d\ge1\) be the least polynomial degree occurring in any \((D_{\nu,k}-\widehat D_{\nu,k})b_i\) and put
\[
 H_i=\big[(D_{\nu,k}-\widehat D_{\nu,k})b_i\big]_d,\qquad i\in\mathbb Z.
\]
Applying the commutation relation for \(\mu=0\) to \(b_i\) and taking the degree-\(d\) part gives
\[
\begin{aligned}
 A H_i
 &=\big[D_{0,1}\big((D_{\nu,k}-\widehat D_{\nu,k})b_i\big)\big]_d\\
 &=\big[(D_{\nu,k}-\widehat D_{\nu,k})(D_{0,1}b_i)\big]_d
 =\Delta H_{i+1}.
\end{aligned}
\]
As in the case \(k=1\), only the linear part \(A\) of \(D_{0,1}\) contributes to the degree-\(d\) component of either composition. The same calculation for \(\mu=\infty\) gives \(B H_i=Q\Delta H_{i-1}\).

Since \(D_{\nu,k}b_0=\widehat D_{\nu,k}b_0\), we have \(H_0=0\). If \(H_i=0\), the two identities give \(\Delta H_{i+1}=Q\Delta H_{i-1}=0\). Since \(Q\) is invertible and \(\Delta\) is injective on homogeneous differential polynomials of positive degree, \(H_{i+1}=H_{i-1}=0\). Thus \(H_i=0\) for all \(i\in\mathbb Z\), contradicting the choice of \(d\). This proves that all primary flows agree in the stated time convention.
\end{proof}

\section{Consequences}

\subsection{Generating series for the dispersionless hierarchy}\label{genuszero}
Following the approach of \cite[Lemma~3.1]{BRcount} for the dispersionless KP hierarchy, we give an elementary proof, in our conventions, of the generating series formulas for the dispersionless 2D-Toda flows (see also \cite{Zab}).

Denote the term at \(\eps=0\) by a superscript \([0]\) and put
\[
 \rho^{[0]}=Qe^{u^P},\qquad V(z)=\sum_{i\ge1}v_{0,i}z^i,\qquad
 W(z)=\sum_{i\ge1}v_{\infty,i}z^i.
\]
Let \(p\) be the symbol of \(\LL\) and denote the dispersionless Lax symbols by \(L(p),\bar L(p)\). Their inverse series at \(\xi=\infty\) are
\begin{equation}\label{inversesymbols}
 p_L(z^{-1})=z^{-1}e^{-V(z)},\qquad p_{\bar L}(z^{-1})=\rho^{[0]}z e^{W(z)}.
\end{equation}
Indeed, changing variables to \(\xi=L(p)\) in the residue of \(L^i\,dp/p\) gives
\(iv_{0,i}=-i[z^i]\log(zp_L(z^{-1}))\) by \eqref{laxcoords}. For \(\bar L\) the change of variables exchanges the expansions at zero and infinity, giving \(iv_{\infty,i}=i[z^i]\log(p_{\bar L}(z^{-1})/(\rho^{[0]}z))\).

\begin{lemma}\label{genflux}
The dispersionless primary flows are given by
\[
 \left(\frac{\partial v_{\nu,i}}{\partial t_0^{(\mu,j)}}\right)^{[0]}
 =\dd R^{\nu,\mu}_{i,j},\qquad
 \left(\frac{\partial u^P}{\partial t_0^{(\mu,j)}}\right)^{[0]}=\dd v_{\mu,j},
 \qquad i,j\ge1,
\]
where the polynomials \(R^{\nu,\mu}_{i,j}\) in \(\rho^{[0]}\) and the \(v_{\nu,k}\) are defined by
\begin{align}
 \sum_{i,j\ge1}R^{0,0}_{i,j}z^iw^j
 &=\log\frac{ze^{-V(w)}-we^{-V(z)}}{z-w},\label{samegen}\\
 \sum_{i,j\ge1}R^{0,\infty}_{i,j}z^iw^j
 &=-\log\left(1-\rho^{[0]}zw e^{V(z)+W(w)}\right),\label{mixedgen}
\end{align}
and the two formulas obtained by exchanging \(0\) and \(\infty\) and interchanging \(V\) and \(W\).
\end{lemma}
\begin{proof}
The equations for \(u^P\) follow from \eqref{laxu}. By the symmetry of the relative theory and Theorem~\ref{main} it suffices to compute the flows of \(V(z)\).

We claim that
\begin{align*}
 \sum_{j\ge1}\frac{w^j}j(L^j)_+(p)
 &=V(w)-\log\left(1-\frac{p}{p_L(w^{-1})}\right),\\
 \sum_{j\ge1}\frac{w^j}j(\bar L^j)_-(p)
 &=-\log\left(1-\frac{p_{\bar L}(w^{-1})}{p}\right).
\end{align*}
Indeed, putting \(P=p_L(w^{-1})\), we have
\[
 1-wL(p)=(1-p/P)\,wP\,\frac{L(P)-L(p)}{P-p}.
\]
The divided difference is \(1\) plus strictly negative powers of \(p\), since \(L(p)=p+O(1)\) at infinity. Taking the nonnegative part of the logarithm and using \(wP=e^{-V(w)}\) gives the first identity. Applying the same factorization to \(\bar L\) in the variable \(p^{-1}\) and retaining only strictly positive powers of \(p^{-1}\) gives the second.

Expanding \(\LL^i b=b+i\eps b_x+O(\eps^2)\) in \eqref{toda}, we obtain at \(\eps=0\) the equation \(TL=p(D_pL_x-D_xL_p)\) for a flow \(T\) with generator \(D\). Differentiation of \(L(p_L(\xi),x)=\xi\) at fixed \(\xi\) gives \(T\log p_L(\xi)=\dd[D(p_L(\xi),x)]\). Using the generators \((L^j)_+/j\) and \(-(\bar L^j)_-/j\) from Section~\ref{sec:lax}, we obtain
\begin{align*}
 \sum_{j\ge1}w^j\left(\frac{\partial V(z)}{\partial t_0^{(0,j)}}\right)^{[0]}
 &=\dd\left(\log\left(1-\frac{p_L(z^{-1})}{p_L(w^{-1})}\right)-V(w)\right),\\
 \sum_{j\ge1}w^j\left(\frac{\partial V(z)}{\partial t_0^{(\infty,j)}}\right)^{[0]}
 &=-\dd\log\left(1-\frac{p_{\bar L}(w^{-1})}{p_L(z^{-1})}\right).
\end{align*}
Substituting the inverse series proves \eqref{mixedgen}. In the first line we expand the logarithm in powers of \(w\), with coefficients that are Laurent series in \(z\). Subtracting \(\log(1-w/z)\) inside the derivative does not affect the flow, since this term is independent of \(x\). The resulting expression is a power series in \(z,w\) divisible by \(zw\), giving \eqref{samegen}.
\end{proof}

For example, taking the coefficient of \(w\) gives
\[
 \left(\frac{\partial V(z)}{\partial t_0^{(0,1)}}\right)^{[0]}
 =\dd\left(\frac{1-e^{-V(z)}}z-v_{0,1}\right),\qquad
 \left(\frac{\partial V(z)}{\partial t_0^{(\infty,1)}}\right)^{[0]}
 =\dd(\rho^{[0]}ze^{V(z)}).
\]

\begin{corollary}\label{genusinvariants}
With a unit insertion the only nonzero invariants are the degree-zero three-point invariants, given by the pairing of the other two insertions. In the absence of unit insertions, up to permutation of the markings and exchange of \(0\) and \(\infty\), the following formulas give all nonzero stable genus zero primary relative invariants with arbitrary signed contact orders.
Let \(a,b,i_1,\ldots,i_m,j_1,\ldots,j_n\) be positive integers and put \(i_I=\sum_{\ell\in I}i_\ell\) for \(I\subseteq\{1,\ldots,m\}\).
\begin{enumerate}
\item If \(a+b=\sum_{\ell=1}^m i_\ell\), then
\[
 \int_{\M_{0,m+2}}c_{0,m+2,0}\left(e_{0,a}\otimes e_{0,b}\otimes
 \bigotimes_{\ell=1}^m e_{0,-i_\ell}\right)
 =\sum_{\substack{I\subseteq\{1,\ldots,m\}\\i_I<b}}
 (-1)^{m+|I|+1}(b-i_I)^{m-1}.
\]
\item If \(a=\beta+\sum_{\ell=1}^m i_\ell\), \(b=\beta+\sum_{\ell=1}^n j_\ell\), \(\beta\ge1\), and \(m,n,h\ge0\) with \(m+n+h\ge1\), then
\[
 \int_{\M_{0,m+n+h+2}}c_{0,m+n+h+2,\beta}\left(
 e_{0,a}\otimes e_{\infty,b}\otimes
 \bigotimes_{\ell=1}^m e_{0,-i_\ell}\otimes
 \bigotimes_{\ell=1}^n e_{\infty,-j_\ell}\otimes e_P^{\otimes h}\right)
 =\beta^{m+n+h-1}.
\]
\end{enumerate}
\end{corollary}
\begin{proof}
For a nonzero primary invariant with \(N\ge3\) markings, \eqref{vdim} gives
\[
 -1+\sum_{j=1}^N\omega(e_{\alpha_j})=N-3.
\]
Thus exactly two insertions have weight zero. If either is the unit, the assertion follows from the unit axiom. Otherwise both are insertions of positive contact order. In degree zero the map is constant, so all relative insertions lie at the same end and any point insertion forces vanishing. In positive degree the compatibility condition \eqref{balance} requires one insertion of positive contact order at each end. These are precisely cases~(1) and~(2), respectively.

By Lemma~\ref{normal} the normal coordinates coincide with the original fields at \(\eps=0\). Since \(\DR_0=1\), formula \eqref{fourierflux} identifies the integrals with the derivatives of the corresponding fluxes with respect to the fields of the remaining insertions, evaluated at the origin and taken in the prescribed degree in \(Q\). The ordered sum cancels the factorial even for repeated insertions. In both cases at least one derivative is taken, so additive constants in the fluxes are immaterial.

Expand the right-hand side of \eqref{samegen} in \(w\) as
\[
 -V(w)-\sum_{k\ge1}\frac{w^k}{kz^k}
 \left(e^{k(V(w)-V(z))}-1\right).
\]
Differentiating with respect to \(v_{0,i_1},\ldots,v_{0,i_m}\) and setting the fields to zero replaces the exponential by \(k^m\prod_{\ell=1}^m(w^{i_\ell}-z^{i_\ell})\). The term \(-V(w)\) does not contribute to \(z^aw^b\). Choosing \(w^{i_\ell}\) precisely for \(\ell\in I\) forces \(k=b-i_I>0\), giving the first formula.

For the second formula the coefficient of \(Q^\beta\) in \eqref{mixedgen} is
\[
 \frac{z^{\beta}w^\beta}{\beta}\exp\left(\beta u^P+\beta V(z)+\beta W(w)\right).
\]
Each of the \(m+n+h\) derivatives contributes a factor \(\beta\), and the powers of \(z,w\) are \(a,b\) by assumption. For \(n=h=0\) this recovers the stable cases of \cite[Proposition B.2]{KW}.
\end{proof}

For \(m=2\) and \(a=b=i_1=i_2=1\), part~(1) of Corollary~\ref{genusinvariants} gives \(-1\), in agreement with Corollary~\ref{fourpoint} at \(g=0\).

\subsection{An explicit equation for \texorpdfstring{\(v_{0,1}\)}{v(0,1)}}
Theorem~\ref{main} also gives explicit nonlinear equations in all genera. For example \(v_{0,1}=\LL^{-1/2}\ell_0\) and
\[
 2\LL^{1/2}v_{0,2}=\ell_0^2+(1+\LL)\ell_{-1}.
\]
Since \(\eps \frac{\partial \ell_0}{\partial t_0^{(0,1)}}=(\LL-1)\ell_{-1}\), elimination of \(\ell_{-1}\) gives the all-genus identity
\begin{equation}\label{exampleflux}
 \frac{\partial v_{0,1}}{\partial t_0^{(0,1)}}=\dd\frac{\Ss}{2\cosh(\eps\dd/2)}(2v_{0,2}-v_{0,1}^2).
\end{equation}
The operator is applied to the entire parenthesis. Indeed
\((1+\LL)^{-1}\LL^{1/2}=1/(2\cosh(\eps\dd/2))\), and since shifts preserve products, \((\LL^{1/2}v_{0,1})^2=\LL^{1/2}(v_{0,1}^2)\).
In particular, writing \(F=v_{0,2}-v_{0,1}^2/2\), the first terms are
\[
 \frac{\partial v_{0,1}}{\partial t_0^{(0,1)}}=\dd F-\frac{\eps^2}{12}\dd^3 F
                 +\frac{\eps^4}{120}\dd^5 F+O(\eps^6).
\]
For the flow \(\frac{\partial}{\partial t_0^{(\infty,1)}}\), equation~\eqref{low} gives
\[
 \frac{\partial v_{0,1}}{\partial t_0^{(\infty,1)}}=\dd\left(\rho^{[0]}+
   \frac{\eps^2}{24}\big(\dd^2 \rho^{[0]}+\rho^{[0]}\,\dd^2u^P\big)\right)
   +O(\eps^4).
\]
In the original DR field \(u^{0,-1}\), equation \eqref{exampleflux} reads
\[
 \frac{\partial u^{0,-1}}{\partial t_0^{(0,1)}}=\dd\frac{1}{2\cosh(\eps\dd/2)}
      \big(2v_{0,2}-(\Ss u^{0,-1})^2\big).
\]
The zero Fourier mode of the flux can be read off directly.

\begin{corollary}\label{fourpoint}
For \(g\ge0\) and \(a\in\mathbb Z\) one has
\[
 \int_{\M_{g,4}}\lambda_g\DR_g(0,0,a,-a)\,
 c_{g,4,0}(e_{0,1}\otimes e_{0,1}\otimes e_{0,-1}\otimes e_{0,-1})
 =-\frac{2a^{2g}}{(2g+2)!}.
\]
At \(g=0\) we use \(a^0=1\). The same formula holds with \(0\) replaced by \(\infty\) in all four insertions.
\end{corollary}
\begin{proof}
By \eqref{balance} at \(\infty\), the degree is zero. Hence \eqref{balance} at \(0\) gives total contact order \(-2\) for every monomial in the geometric flux. By Lemma~\ref{normal}, the flux in the equation for \(u^{0,-1}\) above also has total contact order \(-2\), so the additive constant vanishes. On the zero mode the multiplier \(1/(2\cosh(\eps\dd/2))\) acts by \(1/2\), and \(v_{0,2}\) has the same zero mode as \(u^{0,-2}\) by Lemma~\ref{normal}. Hence the quadratic contribution is the zero mode of \(-\tfrac12(\Ss u^{0,-1})^2\). In the symmetric Fourier expansion with the prefactor \(1/2!\), the coefficient for the ordered pair of Fourier indices \((a,-a)\) is \(-S(i\eps a)^2\). On the geometric side \eqref{fourierflux} assigns DR weight zero to both markings of positive contact order, so the coefficient of \((-\eps^2)^g\) in \(-S(i\eps a)^2\) is the integral in the statement. Finally \(S(z)^2=2(\cosh z-1)/z^2\), giving the asserted coefficient. Interchanging the ends proves the second claim.
\end{proof}

\section{The Frobenius manifold of the 2D-Toda hierarchy}\label{cdm}

We recover the Frobenius manifold of Carlet, Dubrovin and Mertens \cite{CDM} from the two-point functions of Lemma~\ref{genflux}. The duality of David and Strachan \cite{DS}, applied to the underlying \(F\)-manifold of a Frobenius manifold, replaces the unit by an eventual identity \(f\) and the product and invariant metric by
\[
 X\circ_f Y=f^{-1}\circ X\circ Y,\qquad
 g_f(X,Y)=g(f^{-1}\circ X,Y).
\]
The induced multiplication on the cotangent bundle is unchanged, although \(g_f\) need not be flat.

In our situation, the relative quantum product vanishes on \(T\U\) but induces a nontrivial multiplication on \(T^*\U\). We therefore start directly from this cotangent multiplication and ask whether a vector field preserving it can serve as the unit of a Frobenius structure on \(\U\).

By a Frobenius structure we mean a commutative associative tangent product with a flat invariant metric, a flat unit and totally symmetric \(\nabla c\), where \(c(X,Y,Z)=g(X\circ Y,Z)\). We do not require an Euler field.

\begin{proposition}\label{cotunit}
Let \(D\) be a flat torsion-free connection on a finite-dimensional manifold \(M\) and let \(m(a,b)=a\cdot b\) be a commutative associative multiplication on \(T^*M\) with \(D\)-parallel unit \(\mathbf1\). Suppose that \(d^Dm=0\), where \(d^D\) is the exterior covariant derivative and \(m\in\Omega^1(M,S^2TM)\). In flat coordinates \(v_\alpha\) with \(dv_1=\mathbf1\), write \(dv_\alpha\cdot dv_\gamma=dR_{\alpha\gamma}\), with \(R_{\alpha\gamma}=R_{\gamma\alpha}\) and \(R_{1\alpha}=v_\alpha\). Then the flows
\begin{equation}\label{cotflows}
 \frac{\partial v_\alpha}{\partial t^\gamma}=\partial_xR_{\alpha\gamma}
\end{equation}
commute and satisfy \(\partial_{t^\delta}R_{\alpha\gamma}=\partial_{t^\gamma}R_{\alpha\delta}\).

If \(\mathcal L_e m=0\) and \(g^*(a,b)=(a\cdot b)(e)\) is nondegenerate, the inverse metric and the product transported to \(TM\) define a Frobenius structure with flat unit \(e\). Conversely every such structure arises this way with \(D\) its Levi-Civita connection. Writing \(X_a\) for the metric dual of \(a\) and \(\nabla\) for the Levi-Civita connection, we have
\begin{equation}\label{cotrec}
 \frac{\partial v}{\partial t^\gamma}=X_{dv_\gamma}\circ v_x,\qquad
 \nabla_Y X_a=Y\circ X_{\mathcal L_e a}\quad(Da=0).
\end{equation}
\end{proposition}
\begin{proof}
Throughout the proof let \(a,b\) be \(D\)-parallel one-forms. Since contraction with \(a,b\) commutes with covariant differentiation, we have
\[
 d(a\cdot b)(Y,Z)=\big((d^Dm)(Y,Z)\big)(a,b)=0.
\]
Taking \(a=dv_\alpha\), \(b=dv_\gamma\) gives the local primitives \(R_{\alpha\gamma}\). We may choose them symmetric by commutativity and take \(R_{1\alpha}=v_\alpha\) since \(dv_1\) is the unit.

For any function \(h\) on \(M\), the chain rule and \eqref{cotflows} give
\[
 \frac{\partial h}{\partial t^\delta}
 =\sum_\mu\frac{\partial h}{\partial v_\mu}\partial_x R_{\mu\delta}
 =(dh\cdot dv_\delta)(v_x).
\]
In particular \(\partial_{t^\delta}R_{\alpha\gamma}
=((dv_\alpha\cdot dv_\gamma)\cdot dv_\delta)(v_x)\) is symmetric in all three indices by associativity and commutativity. Applying \(\partial_x\) gives commutativity of the flows.

Suppose now that \(e\) preserves \(m\) and \(g^*\) is nondegenerate. By definition \(X_a\circ X_b=X_{a\cdot b}\) and \(X_{\mathbf1}=e\). The metric is invariant since
\[
 g(X_a\circ X_b,X_c)=((a\cdot b)\cdot c)(e)
\]
is symmetric in \(a,b,c\). Thus \((dh\cdot dv_\delta)(v_x)=dh(X_{dv_\delta}\circ v_x)\), proving the first identity in \eqref{cotrec}.

To determine the Levi-Civita connection, observe that Cartan's formula, \(d(a\cdot b)=0\) and \(\mathcal L_e m=0\) give
\[
 d g^*(a,b)=\mathcal L_e(a\cdot b)
 =(\mathcal L_e a)\cdot b+a\cdot\mathcal L_e b.
\]
Define a connection by prescribing \(\nabla_Y a=Y^\flat\cdot\mathcal L_e a\) on a \(D\)-parallel coframe. Since
\[
 g^*(\nabla_Y a,b)=((\mathcal L_e a)\cdot b)(Y),
\]
the preceding identity is precisely metric compatibility. Moreover,
\[
 (\nabla_Y a)(Z)=(Y^\flat\cdot Z^\flat\cdot\mathcal L_e a)(e)
\]
is symmetric in \(Y,Z\). As the coframe consists of closed forms, this proves that the torsion vanishes. Raising the index gives the second identity in \eqref{cotrec}. Since \(e\) preserves the product, it also preserves its unit \(\mathbf1\), so \(\nabla e=0\).

We next prove total symmetry of the covariant derivative of the cubic tensor \(g(X\circ Y,Z)\). By metric compatibility it suffices to check symmetry in \(Y,Z\) of
\[
 ((\nabla_Y m)(a,b))(Z)
 =(\nabla_Y(a\cdot b))(Z)
 -\big((\nabla_Y a)\cdot b+a\cdot(\nabla_Y b)\big)(Z).
\]
The first term is symmetric since \(a\cdot b\) is closed and \(\nabla\) is torsion-free. The second is
\[
 \big(Y^\flat\cdot Z^\flat\cdot
 ((\mathcal L_e a)\cdot b+a\cdot\mathcal L_e b)\big)(e),
\]
which is symmetric as well.

Finally, put \(W=X_{\mathcal L_e a}\). Differentiating \(\nabla_Z X_a=Z\circ W\) and antisymmetrizing gives
\begin{align*}
 R^\nabla(Y,Z)X_a
 &=(\nabla_Y\circ)(Z,W)-(\nabla_Z\circ)(Y,W)
   +Z\circ\nabla_Y W-Y\circ\nabla_Z W\\
 &=Z\circ\nabla_Y W-Y\circ\nabla_Z W
\end{align*}
by the symmetry just proved. Since \(\nabla e=0\), we have \(R^\nabla(Y,Z)e=0\), hence \(R^\nabla(e,Z)=0\) by the pair symmetry of the curvature tensor. Taking \(Y=e\) gives \(\nabla_Z W=Z\circ\nabla_e W\). Substituting back, we obtain \(R^\nabla(Y,Z)X_a=0\) by associativity. The fields \(X_a\) span the tangent bundle, proving flatness.

Conversely, let \(D\) be the Levi-Civita connection of a Frobenius structure with flat unit \(e\). Transporting the product to \(T^*M\) gives a parallel unit \(e^\flat\). Total symmetry of the covariant derivative of the cubic gives \(d^Dm=0\) by raising two indices. It also gives
\[
 (D_e\circ)(Y,Z)=(D_Y\circ)(e,Z)=0,
\]
since \(e\circ Z=Z\) and \(De=0\). Thus \(\mathcal L_e m=D_e m=0\), and invariance gives \((a\cdot b)(e)=g(X_a\circ X_b,e)=g^*(a,b)\).
\end{proof}

We now explain how the cotangent multiplication considered in the preceding proposition arises from the relative quantum product. Let \(V_i\) be the span of the classes of weight \(i\). For labels \(\alpha\) of \(V_0\) put \(y^\alpha=u^\alpha\), \(v_1=u^P\) and recall that \(v_{\nu,k}=u^{\nu,-k}\) at \(\eps=0\) by Lemma~\ref{normal}. By \eqref{vdim}, every nonzero genus zero primary invariant has exactly two insertions of weight zero. With these two insertions fixed, the generating function in the remaining insertions is \(R_{\alpha\gamma}(v)\) up to a constant. For two relative insertions this follows from \eqref{fourierflux} at \(\eps=0\) and Lemma~\ref{genflux}, and otherwise from the unit axiom. Thus the genus zero primary potential is, modulo quadratic terms,
\[
 F_0=\frac12\sum_{\alpha,\gamma}y^\alpha y^\gamma R_{\alpha\gamma}(v),
 \qquad R_{1\alpha}=R_{\alpha1}=v_\alpha,\qquad
 R_{(\nu,i)(\mu,j)}=R^{\nu,\mu}_{i,j}.
\]
On \(\U=\{y=0\}\) we thus have \(V_1\star V_1=0\) and \(V_0\star V_0\subset V_0\). Via \(\eta\) we identify \(e_\alpha\in V_0\) with \(dv_\alpha\), obtaining the cotangent multiplication
\begin{equation}\label{relcot}
 dv_\alpha\cdot dv_\gamma=dR_{\alpha\gamma},\qquad \mathbf1=du^P.
\end{equation}

For the restriction \(D\) of the relative theory's flat connection to \(\U\), the forms \(dv_\alpha\) are parallel. Thus \eqref{relcot} gives \(D\mathbf1=0\) and \(d^Dm=0\).

\begin{proposition}\label{cdmprop}
The multiplication \eqref{relcot} has the affine symmetry
\[
 e=\sum_{\nu\in\{0,\infty\}}s_\nu\left(
 \frac{\partial}{\partial v_{\nu,1}}+
 \sum_{k\ge1} k v_{\nu,k}\frac{\partial}{\partial v_{\nu,k+1}}\right),
 \qquad s_0=-1,\quad s_\infty=1 .
\]
Under the change of coordinates \eqref{inversesymbols}, the product \eqref{relcot} and its pairing with \(e\) coincide on \(M_0\) with the cotangent product and metric of Carlet, Dubrovin and Mertens \cite{CDM}. Their Frobenius manifold has
\[
 g^*(dv_\alpha,dv_\gamma)=e(R_{\alpha\gamma}),\qquad
 E=2\frac{\partial}{\partial u^P}
 +\sum_{\nu\in\{0,\infty\}}\sum_{k\ge1} k v_{\nu,k}\frac{\partial}{\partial v_{\nu,k}}
\]
as contravariant metric and Euler field.
\end{proposition}

\begin{remark}
In our notation, the ambient infinite-dimensional affine manifold \(M\) of Carlet, Dubrovin and Mertens \cite[Section 1.3]{CDM} consists of pairs of Laurent series
\[
 L(p)=p+\sum_{i\le0}\ell_i p^i,\qquad
 \bar L(p)=\frac{\rho}{p}+\sum_{i\ge0}\bar\ell_i p^i,
\]
where \(L(p)-p\) is holomorphic in a neighbourhood of the closed exterior disk \(\{|p|\ge1\}\) in the Riemann sphere and \(\bar L(p)-\rho/p\) is holomorphic in a neighbourhood of the closed unit disk \(\{|p|\le1\}\).

The Frobenius manifold \(M_0\) is the open subset of \(M\) defined by the following three conditions on \(\rho\) and \(w(p)=L(p)+\bar L(p)\).
\begin{enumerate}
\item \(\rho\ne0\).
\item \(w'(p)\ne0\) for every \(p\in S^1\).
\item \(w\) maps \(S^1\) injectively onto a positively oriented simple closed curve enclosing the origin.
\end{enumerate}
Geometrically, the map \((L,\bar L)\mapsto w|_{S^1}\) exhibits \(M_0\) as a fibration over the space of such parametrized analytic curves. The fibres are two-dimensional, with local coordinates \(\log\rho\) and \(\bar\ell_0\).

Our vacuum corresponds to \(L(p)=p\), \(\bar L(p)=Q/p\). For real \(0<Q<1\) we have
\[
 w(e^{i\theta})=(1+Q)\cos\theta+i(1-Q)\sin\theta,
\]
which parametrizes a positively oriented ellipse centred at the origin. For \(Q=r e^{2i\varphi}\) with \(0<r<1\), taking \(p=e^{i(\theta+\varphi)}\) gives the same ellipse with \(Q\) replaced by \(r\), rotated through the angle \(\varphi\). The vacuum belongs to \(M_0\) whenever we specialize the Novikov variable to \(0<|Q|<1\). Thus, we can regard the formal genus zero construction as taking place near such a vacuum, where the analytic Frobenius structure of \cite{CDM} is available. The comparison of cotangent products can still be performed entirely formally.
\end{remark}

\begin{proof}[Proof of Proposition~\ref{cdmprop}]
We compare Laurent coefficients at \(p=0\) and \(p=\infty\), using the tangent and cotangent spaces of \(M_0\) for metric duality and the Levi-Civita connection. Recall from \eqref{inversesymbols} that
\[
 p_L(z^{-1})=z^{-1}e^{-V(z)},\qquad
 p_{\bar L}(z^{-1})=\rho^{[0]}ze^{W(z)},\qquad \rho^{[0]}=Qe^{u^P}.
\]
For \(A,B\in\{L,\bar L\}\) put \(p=p_A(z^{-1})\), \(q=p_B(w^{-1})\). Differentiating the inverse series with \(z,w\) held fixed, we obtain
\[
 \theta_A(z):=-d\log p,\qquad
 \theta_L(z)=dV(z),\qquad \theta_{\bar L}(z)=-du^P-dW(z).
\]
Here and below \(d\log f\) stands for \(df/f\).

We claim that \(\theta_A(z)\cdot\theta_B(w)=d\log(p-q)\). Indeed, by \eqref{relcot} the coefficient of \(z^iw^j\) in \(dV(z)\cdot dV(w)\) is \(dR^{0,0}_{i,j}\). For \(A=B=L\) the numerator in \eqref{samegen} is \(zw(q-p)\), so differentiation gives
\[
 dV(z)\cdot dV(w)=d\log(q-p)=d\log(p-q).
\]
For \(A=L\), \(B=\bar L\), equation \eqref{mixedgen} gives
\(dV(z)\cdot dW(w)=-d\log(1-q/p)\). Since \(du^P\) is the unit,
\[
 \theta_L(z)\cdot\theta_{\bar L}(w)
 =-dV(z)+d\log(1-q/p)=d\log(p-q).
\]
Finally, for \(A=B=\bar L\) the numerator in the formula obtained from \eqref{samegen} by exchanging \(0\) and \(\infty\) is
\(\rho^{[0]}zw(q^{-1}-p^{-1})\). Hence
\begin{align*}
 \theta_{\bar L}(z)\cdot\theta_{\bar L}(w)
 &=du^P+dW(z)+dW(w)+dW(z)\cdot dW(w)\\
 &=d\log(pq)+d\log(q^{-1}-p^{-1})=d\log(p-q).
\end{align*}

To return to the Lax symbols, denote by \(dA(p)\) the differential of the coefficients of \(A\) with \(p\) held fixed. Differentiating \(A(p_A(z^{-1}))=z^{-1}\) with \(z\) held fixed gives
\[
 0=dA(p)+A'(p)\,dp,\qquad dA(p)=pA'(p)\theta_A(z).
\]
Using the analogous formula for \(B\) and multiplying
\[
 \theta_A(z)\cdot\theta_B(w)
 =\frac{q\theta_B(w)-p\theta_A(z)}{p-q}
\]
by \(pqA'(p)B'(q)\), we obtain the cotangent product of \cite[(1.17)]{CDM},
\[
 dA(p)\cdot dB(q)=\frac{pq}{p-q}
 \big(A'(p)dB(q)-B'(q)dA(p)\big).
\]

The translations \(L\mapsto L-t\), \(\bar L\mapsto\bar L+t\) preserve this product, since they leave both the differentials of the coefficients and the derivatives in \(p,q\) unchanged. Their generator \(e\) fixes \(u^P\), since it fixes \([p^{-1}]\bar L(p)=Qe^{u^P}\). Taking \(A=L,\bar L\) for \(\nu=0,\infty\), respectively, we get
\[
 e(v_{\nu,k})=e\left(\frac{\res A^k}{k}\right)
 =s_\nu\res A^{k-1}
 =\begin{cases}s_\nu,&k=1,\\ s_\nu(k-1)v_{\nu,k-1},&k>1.\end{cases}
\]
This is the field in the statement. Evaluating the cotangent product on \(e\) gives
\[
 g^*(dA(p),dB(q))=\frac{pq}{p-q}
 \big(A'(p)e(B(q))-B'(q)e(A(p))\big),
\]
which is precisely \cite[(1.16)]{CDM}. On \(M_0\), \(\rho^{[0]}=Qe^{u^P}\ne0\) and \(L^\prime+\bar L^\prime\) has no zero on the unit circle. Nondegeneracy and the Frobenius structure therefore follow from \cite[Proposition 1.1 and Theorem 1.2]{CDM}.

Finally, the Euler field of \cite[(1.23)]{CDM} satisfies \(E(A)=A-pA'\). Comparing the coefficients of \(p^{-1}\) for \(A=\bar L\) gives \(E(u^P)=2\), while
\[
 E(v_{\nu,k})=\res A^k-\frac1k\res p\partial_p A^k=k v_{\nu,k},
\]
since \(p\partial_p A^k\) has zero constant term.
\end{proof}

\begin{remark}
In genus zero the primary flows \(\frac{\partial}{\partial t_0^{(\nu,k)}}\), with \(\nu\in\{0,\infty\}\) and \(k\ge1\), give two descendant sequences of the principal hierarchy of \(M_0\). As in \cite[Section~2.1]{CM}, we restrict in this remark to the open neighbourhood of the vacuum in \(M_0\) where \(L\) and \(\bar L\) have no zeros on the closed exterior and interior disks, respectively. Recall that the orthogonal calibration of Carlet and Mertens \cite[Proposition~24 and Remark~27]{CM} consists of generating series of functions on this neighbourhood,
\[
 \widetilde\theta_{\widehat\gamma}(\zeta)=\sum_{p\ge0}\widetilde\theta_{\widehat\gamma,p}\zeta^p,
 \qquad \widehat\gamma\in\mathbb Z\cup\{u,v\},
\]
where \(\zeta\) is a formal parameter and \(u,v\) are two additional labels. The functions \(\widetilde\theta_{\widehat\gamma,0}\) are flat coordinates, and the higher coefficients satisfy the descendant recursion
\[
 \nabla_Y d\widetilde\theta_{\widehat\gamma,p+1}
 =Y^\flat\cdot d\widetilde\theta_{\widehat\gamma,p},\qquad p\ge0,
\]
where \(\nabla\) is the Levi-Civita connection of \(g\). The flow \(\frac{\partial}{\partial\widetilde t^{\widehat\gamma,p}}\) of descendant level \(p\) acts on the coordinates \(v_\alpha\) by
\[
 \frac{\partial v_\alpha}{\partial\widetilde t^{\widehat\gamma,p}}=(dv_\alpha\cdot d\widetilde\theta_{\widehat\gamma,p})(v_x).
\]
Here \(v_x\) is the tangent vector to the loop in \(M_0\). Orthogonality means that
\[
 g^*(d\widetilde\theta_{\widehat\alpha}(-\zeta),d\widetilde\theta_{\widehat\gamma}(\zeta))
 =g^*(d\widetilde\theta_{\widehat\alpha,0},d\widetilde\theta_{\widehat\gamma,0}).
\]

In our notation, formulas (51a) and (51f) of \cite{CM} give
\[
 \widetilde\theta_u(\zeta)=\res\frac{e^{\zeta\bar L}-1}{\zeta},\qquad
 \widetilde\theta_0(\zeta)=-\res\frac{e^{\zeta\bar L}-e^{-\zeta L}}{\zeta}.
\]
Replacing \(\widetilde\theta_0\) by \(-\widetilde\theta_0-\widetilde\theta_u\) amounts to a constant change of flat coordinates and preserves the above orthogonality relation, since both sides transform in the same way. Expanding the exponentials and using \eqref{laxcoords} at \(\eps=0\), we find
\[
 \widetilde\theta_{u,p}=\frac{v_{\infty,p+1}}{p!},\qquad
 -\widetilde\theta_{0,p}-\widetilde\theta_{u,p}
 =\frac{(-1)^p}{p!}v_{0,p+1}.
\]
By Lemma~\ref{genflux} and \eqref{relcot}, the primary flow \(\frac{\partial}{\partial t_0^{(\nu,k)}}\) acts on \(v_\alpha\) by \((dv_\alpha\cdot dv_{\nu,k})(v_x)\). Thus for \(p\ge0\) we obtain
\[
 \begin{aligned}
 \frac1{p!}\left(\frac{\partial}{\partial t_0^{(\infty,p+1)}}\right)^{[0]}
 &=\frac{\partial}{\partial\widetilde t^{u,p}},\\
 \frac{(-1)^p}{p!}\left(\frac{\partial}{\partial t_0^{(0,p+1)}}\right)^{[0]}
 &=-\frac{\partial}{\partial\widetilde t^{0,p}}-\frac{\partial}{\partial\widetilde t^{u,p}}.
 \end{aligned}
\]
After the indicated rescaling, contact order \(p+1\) corresponds to descendant level \(p\). These two sequences form only part of the extended hierarchy. It remains an interesting question whether the other flows of the extended hierarchy can also be constructed from the relative Gromov--Witten theory of \(\PP^1\).
\end{remark}

\end{document}